\pdfoutput=1%
\documentclass{00_config/ifacconf}

\usepackage{csquotes}

\usepackage{lipsum}

\usepackage{amsmath,amssymb,amsfonts} %
\usepackage{mathtools}  %
\usepackage{bm}         %
\usepackage{siunitx}	%

\usepackage{hyphenat}           %
\usepackage{enumerate}
\usepackage{paralist}
\usepackage{lipsum} %

\usepackage{graphicx}

\usepackage{tikz}
\usepackage{pgfplots}
\usetikzlibrary{external}
\pgfplotsset{compat=newest}
\usepgfplotslibrary{fillbetween}
\usetikzlibrary{math} %
\usetikzlibrary{shapes.geometric, arrows, positioning}
\usepgfplotslibrary{statistics}

\usepackage{algpseudocode}

\usepackage{xcolor} %

\usepackage{natbib} %

\usepackage{glossaries}

\definecolor{SoftOrange}{RGB}{255, 239, 213} %
\definecolor{myblue}{rgb}{0.00000,0.26667,0.58431}%
\definecolor{mygreen}{rgb}{0.65000,0.81000,0.23000}%
\definecolor{mygreenfill}{rgb}{0.74902,1.00000,0.00000}

\pgfplotsset{colormap={mymap}{rgb=(0.65000,0.81000,0.23000) rgb=(0.00000,0.26667,0.58431)}}

\newglossary[alg]{abb}{asi}{aso}{Abbreviations}

\newtheorem{theorem}{Theorem}
\newtheorem{definition}{Definition}

\newtheorem{remark}{Remark}
\newtheorem{proposition}{Proposition}

\newtheorem{assumption}{Assumption}

\definecolor{myblue}{rgb}{0.00000,0.26667,0.58431}
\definecolor{mygreen}{rgb}{0.65000,0.81000,0.23000}
\definecolor{mygreenfill}{rgb}{0.74902,1.00000,0.00000} %
\definecolor{darkgreen}{RGB}{56, 110, 35}%
\definecolor{darkred}{rgb}{0.38431,0.04314,0.04314}%

\newif\ifshowbullets
\showbulletstrue   %

\DeclareMathOperator{\tr}{Tr}
\DeclareMathOperator{\vect}{vec}

\newacronym{lq}{LQ}{linear quadratic}
\newacronym[plural=PGs,firstplural=policy gradients]{pg}{PG}{policy gradient}

\usepackage{fancyhdr}
\fancypagestyle{firstpage}{
  \fancyhf{}%
  \fancyhead[C]{\footnotesize\copyright~2026 the authors. This work has been accepted to IFAC for publication under a Creative Commons Licence CC-BY-NC-ND.}
  
}

\begin{document}

\begin{frontmatter}
\title{Policy Gradient Methods for Continuous-Time Linear~Quadratic Games}
\author[First]{Felix Thömmes} 
\author[First]{Lucas Günther} 
\author[First]{Karl Handwerker} 
\author[First]{Paul Krüger} 
\author[First]{Balint Varga}
\author[First]{Sören Hohmann}
\address[First]{Institute of Control Systems, Karlsruhe Institute of Technology, Karlsruhe, Germany,  (e-mail: felix.thoemmes@kit.edu)}
\begin{abstract}
This paper presents the vanilla, natural, and quasi-Newton policy gradients for continuous-time linear quadratic games, providing the first formulation of gradient-based adaptation in this setting. 
We show that all variants share exactly the set of feedback Nash equilibria as their stationary points and complement the theory with a numerical comparison of convergence rates and computational costs.
We further construct counterexamples exhibiting saddle-induced divergence and attracting limit cycles known from discrete-time games, demonstrating that such non-convergent phenomena are not artifacts of temporal discretization but inherent to multi-agent gradient-based learning itself.
\end{abstract}
\end{frontmatter}
\thispagestyle{firstpage}

\glsresetall
\section{Introduction}
\label{sec:introduction}

Gradient-based learning has emerged as a scalable and conceptually simple paradigm for multi-agent control. From a game-theoretic perspective, such methods allow agents to dynamically adapt their feedback policies without knowledge of the other players’ cost functions, making them appealing for distributed and uncertain environments where they have achieved impressive empirical success (\cite{vinyals2019grandmaster, lanctot2017unified, shalev2016safe, bansal2018emergent}). 
A central question is whether such learning dynamics reliably converge to a Nash equilibrium, the natural solution concept in non-cooperative settings without coordination.

The \gls{lq} framework offers a tractable yet expressive environment for addressing this question. Beyond enabling analytical insights, it is a widely used and established control-theoretic design choice for various engineering applications (\cite{engwerda2005lq, varga2024toward, gunther2025inverse}). 
Gradient-based methods, most notably the vanilla, natural, and Newton-type gradients, are well understood in single-player \gls{lq} control (\cite{fazel2018global, giessler2026data}) and, to some extent, in discrete-time \gls{lq} games (e.g., \cite{mazumdar2020policy}). However, a formulation of these gradients for continuous-time \gls{lq} games has so far been missing, leaving a methodological gap in the continuous-time literature.

Recent results in discrete-time \gls{lq} games have further revealed that gradient learning can exhibit non-convergent behavior in infinite-horizon general-sum settings (\cite{mazumdar2020policy}), despite several structurally restricted cases admitting global convergence guarantees. This raises the question of whether such pathologies arise from discretization artifacts or reflect intrinsic limitations of multi-agent gradient-based learning. 
Structural differences between continuous- and discrete-time \gls{lq} formulations, e.g., quadratic and implicitly coupled Riccati equations versus cubic and explicitly coupled equations (\cite{nortmann2025feedback}), suggest that gradient learning in continuous-time \gls{lq} games may exhibit qualitatively different behavior.

\subsection{Related Work}

\Gls{pg} methods in \gls{lq} settings have received significant attention in recent years. In the single-player case, \cite{fazel2018global} established global convergence guarantees for gradients in discrete-time systems and provided a comparison of vanilla, natural, and Gauss-Newton updates; analogous continuous-time results were obtained in~\cite{bu2020policy}.

In multi-player \gls{lq} settings, research has focused on discrete-time games and mainly on the vanilla gradient. Convergence guarantees are known for several special cases, including infinite-horizon zero-sum games 
(\cite{zhang2019policy}), 
finite-horizon potential games (\cite{HOSSEINIRAD2026112643}), finite-horizon general-sum games with additive system noise (\cite{hambly2023policy}), stochastic deep structured games (\cite{roudneshin2020reinforcement}), and scalar two-player infinite-horizon general-sum games (\cite{salizzoni2025convergence}). Nonetheless, \cite{mazumdar2020policy} demonstrated that infinite-horizon general-sum games admit saddle points and limit cycles, yielding counterexamples to global convergence guarantees. 

In contrast, continuous-time \gls{lq} games remain unexplored from a learning perspective. Existing research has focused on equilibrium characterization and computation (\cite{bacsar1998dynamic, engwerda2005lq, engwerda2007algorithms, possieri2015algebraic}), without formulating or analyzing the learning dynamics themselves.

\subsection{Contributions}

To the best of our knowledge, this paper provides the first formulation and characterization of \gls{pg} methods for continuous-time \gls{lq} games. Our main contributions are:
\begin{enumerate}
    \item[(i)] We derive the vanilla, natural, and quasi-Newton \gls{pg} for continuous-time \gls{lq} games and provide a unified representation revealing their structural relationship. %
    \item[(ii)] We show that the stabilizing stationary points of all gradient variants coincide with the set of feedback Nash equilibria.
    \item[(iii)] We empirically compare convergence rates and computational costs.
    \item[(iv)] We construct counterexamples exhibiting unbounded divergence and stable limit cycles, showing that non-convergent phenomena persist in continuous time.
\end{enumerate}

Together, these results bring the study of \gls{pg} methods in 
continuous-time \gls{lq} games to the same level of methodological completeness as its discrete-time counterpart.
\section{Problem Formulation}
\label{sec:problem_formulation}

We consider an $N$-player general-sum infinite-horizon continuous-time \gls{lq} game.  
The shared system dynamics are given by
\begin{equation}
    \dot x(\tau) = A x(\tau) + \sum_{i=1}^N B_i u_i(\tau), 
    \qquad x(0) = x_0 \sim \mathcal{D}_0,
    \label{eq:dynamics}
\end{equation}
where $x(\tau) \in \mathbb{R}^n$ denotes the state, $u_i(\tau) \in \mathbb{R}^{m_i}$ the control input of player $i \in \mathcal{N} := \{1,\dots,N\}$, $A$ the system matrix, $B_i$ the input matrix of player $i \in \mathcal{N}$, and $\mathcal{D}_0$ the initial state distribution with full rank covariance $\Sigma_0 \succ 0$.

\vspace{0.3em}
\begin{assumption} \label{ass:stabilizability}
    The system is jointly stabilizable by all players, i.e., $(A,[B_1,\dots,B_N])$ is stabilizable.
\end{assumption}

We restrict our attention to linear state-feedback policies
\begin{equation}\label{eq:policies}
u_i(\tau) = -K_i x(\tau), \qquad \forall \, i \in \mathcal{N},
\end{equation}
with feedback gain matrices $K_i\in\mathbb{R}^{m_i\times n}, \forall i\in\mathcal{N},$ and denote $K := \operatorname{col}\!\left(\vect (K_i)\right)_{i=1}^N \in \mathbb{R}^d$, where $d := \sum_{i=1}^N m_i n$.
We refer to the feedback gains of all players except $i$ as $K_{\neg i}$.
The resulting closed-loop dynamics are
\begin{equation}\label{eq:closed_loop}
    \dot x(\tau) = F(K) x(\tau), 
    \qquad F(K) := A - \sum_{i=1}^N B_i K_i.
\end{equation}
We denote by $\mathcal{K} \subseteq \mathbb{R}^d$ the set of stabilizing feedback gains, i.e., 
the set of all $K$ for which $F(K)$ is Hurwitz, which is non-empty if and only if Assumption~\ref{ass:stabilizability} holds.

Each player $i \in  \mathcal{N}$ seeks to minimize an individual quadratic cost function $J_i : \mathcal{K}\to\mathbb{R}$
\begin{align}
    \label{eq:cost}
    J_i(K) 
    &= \mathbb{E}_{x_0 \sim  \mathcal{D}_0} \left[ \int_0^\infty 
    \Big( x^\top Q_i x 
        + \sum_{j=1}^N u_j^\top R_{ij} u_j
    \Big) \, d\tau \right]
\end{align}
where $Q_i \in \mathbb{R}^{n \times n}$ and $R_{ij} \in \mathbb{R}^{m_j \times m_j}, \, \forall \, i, j \in \mathcal{N}$, denote the state and control weighting matrices, respectively.
We define the cost as a function of the feedback gains $K$ since $x(\tau)$ and $u_j(\tau), \, \forall \, j \in \mathcal{N}$, are induced by $K$ through~\eqref{eq:dynamics} and~\eqref{eq:policies}.

\vspace{0.3em}
\begin{assumption} \label{ass:cost_def}
The state and control weighting matrices satisfy $Q_i \succ 0, R_{ii} \succ 0$, and $R_{ij} \succeq 0$ for all $i,j\in\mathcal{N}, j\neq i$.
\end{assumption}

For $K \in \mathcal{K}$, we define $P_i\succ 0, \, \forall \, i \in \mathcal{N}$, and $X\succ 0$ as the unique solutions of the Lyapunov equations
\begin{align}
    F^\top(K) P_i + P_i F(K) + Q_i + \sum_{j=1}^N K_j^\top R_{ij} K_j &= 0, \label{eq:Pi_lyap}\\
    F(K) X + X F^\top(K) + \Sigma_0 &= 0, \label{eq:X_lyap}
\end{align}
respectively. $P_i$ represents the cost as \( J_i(K) = \tr(P_i \Sigma_0) \) (\cite{bu2020policy}) and $X$ the state covariance.

\vspace{0.3em}
\begin{definition}%
    \label{def:FNE}
    A tuple $K^\star \in \mathcal{K}$ is a feedback Nash equilibrium if, for every player $i \in \mathcal{N}$,
    \begin{equation}
    \label{eq:def_FNE}
        J_i(K_i^\star, K_{\neg i}^\star)
        \le
        J_i(K_i, K_{\neg i}^\star),
        \quad \forall K_i \in \mathcal{K}_i^\star,
    \end{equation}
    where $\mathcal{K}_i^\star := \{K_i \mid (K_i, K_{\neg i}^\star) \in \mathcal{K}\}$ denotes the open set of stabilizing feedback gains of player~$i$ given $K_{\neg i}^\star$.
\end{definition}

Infinite-horizon \gls{lq} games may admit zero, finitely many, or infinitely many feedback Nash equilibria (\cite{engwerda2005lq}). 
We denote by $\mathcal{K}^{\mathrm{Nash}} \subseteq \mathcal{K}$ the set of all feedback Nash equilibria.

We now define the unified formulation of gradient-based learning dynamics studied in this work.
Given the game defined by~\eqref{eq:dynamics}--\eqref{eq:cost}, 
the individual adaptation law of player $i$ is
\begin{equation}\label{eq:ind_gradient}
    \dot{K}_i(K)
    = - \gamma_i \, C_i^u(K) \, \nabla_{K_i} J_i\big(K\big) \, C_i^x(K),
\end{equation}
where $\gamma_i > 0$ is a learning rate and the matrices $C_i^u(K) \succ 0 \in \mathbb{R}^{m_i \times m_i}$ and $C_i^x(K) \succ 0 \in \mathbb{R}^{n \times n}$ act as preconditioners on the control and state dimensions, respectively, distinguishing different gradient variants.
Defining the stacked gradient mapping $\omega : \mathcal{K}\to \mathbb{R}^d$
\begin{equation} \label{eq:def_omega}
    \omega(K)
    := \begin{bmatrix} \vect\big(\nabla_{K_1} J_1(K)\big) \\[-1mm]
        \vdots \\[-1mm] \,\vect\big(\nabla_{K_N} J_N(K)\big)
    \end{bmatrix},
\end{equation}
the combined \gls{pg} dynamics can be compactly written as
\begin{equation}\label{eq:gradient_dynamics}
    \dot{K}(K) = -\Gamma \, C(K) \, \omega(K),
\end{equation}
with learning rates $\Gamma := \operatorname{diag}\big(\gamma_i I_{m_i n}\big)_{i=1}^N \succ 0$ and total preconditioner $C(K) := \operatorname{diag}\big(C_i^{x}(K) \otimes C_i^u(K)\big)_{i=1}^N \succ 0$, where $\otimes$ is the Kronecker product.
The dynamics \eqref{eq:gradient_dynamics} define an autonomous dynamical system on the parameter space $\mathcal{K}$, whose trajectories are denoted by $K(t)$.

\vspace{0.3em}
\begin{remark}
\label{rem:matrix_vs_vec}
The vectorized form~\eqref{eq:gradient_dynamics} highlights the structural role of the preconditioners~$C_i^u$ and~$C_i^x$,
which distinguish different gradient variants through a linear transformation 
of the underlying vector field.
\end{remark}

\vspace{0.3em}
\begin{remark}
Note that the game~\eqref{eq:dynamics}--\eqref{eq:cost} is defined along the planning horizon $\tau$, whereas the adaptation dynamics~\eqref{eq:gradient_dynamics} evolve along the independent adaptation time $t$. In particular, the feedback gains $K$ are treated as constant along the planning horizon~$\tau$.
\end{remark}

The goal of this work is to derive formulae of the vanilla, natural, and quasi-Newton \gls{pg} for the game defined by~\eqref{eq:dynamics}--\eqref{eq:cost} and to investigate the resulting gradient dynamics~\eqref{eq:gradient_dynamics} in terms of convergence and computational efficiency.
In particular, we want to determine whether the non-convergent phenomena reported in discrete-time settings persist in the continuous-time case.
\section{Policy Gradients for Continuous-Time Linear Quadratic Games}
\label{sec:gradients}

This section states analytical expressions of the \emph{vanilla}, \emph{natural}, and \emph{quasi-Newton} \glspl{pg} for the continuous-time \gls{lq} game introduced in Section~\ref{sec:problem_formulation}.  
Each gradient induces a distinct dynamical system~\eqref{eq:gradient_dynamics}, yet, as shown later, all share the same stationary points, coinciding with the feedback Nash equilibria of the game.

\subsection{Vanilla Gradient}

We begin with the vanilla \gls{pg}, which follows directly from differentiating each player's cost with respect to its feedback gain
\begin{equation}
    \nabla_{K_i}^{\mathrm{van}} J_i(K)
    := \nabla_{K_i} J_i(K)
\end{equation}

\vspace{0.3em}
\begin{proposition}
\label{prop:vanilla_gradient}
For any $K \in \mathcal{K}$, the vanilla policy gradient of player $i$ is given by
\begin{equation}
    \nabla_{K_i}^{\mathrm{van}} J_i(K)
    = 2\bigl(R_{ii} K_i - B_i^\top P_i \bigr) X.
    \label{eq:vanilla_gradient}
\end{equation}
\end{proposition}

\begin{pf}
The result follows from a Lagrangian argument inspired by~\cite{knapp1972optimal} and extended to the multi-player setting. 
We treat \(K_i\) as additional state with trivial dynamics \(\dot{K}_i(\tau) = 0\) and introduce adjoint variables \(\lambda_i(\tau)\) and \(\Lambda_i(\tau)\) for \(x(\tau)\) and \(K_i(\tau)\), respectively. 
Define the Hamiltonian associated with the cost~\eqref{eq:cost} as
\begin{equation}
    H_i(x,K_i,\lambda_i)
    := x^\top \Bigl(Q_i + \sum_{j=1}^N K_j^\top R_{ij} K_j \Bigr) x
      + \lambda_i^\top F x,
\end{equation}
which is independent of \( \Lambda_i(\tau) \) due to \( \dot{K}_i(\tau) = 0 \).
The canonical equations yield
\begin{equation}
    \dot{\Lambda}_i = - \nabla_{K_i} H_i
      = -2 R_{ii} K_i x x^\top + B_i^\top \lambda_i x^\top.
\end{equation} 
A standard result from optimal control theory (see, e.g.,~\cite{bryson2018applied}, pp.~48--49) states that the derivative of the cost with respect to an initial condition equals the initial value of the corresponding adjoint variable, i.e.,
\begin{equation}
    \nabla_{K_i} J_i =
    \Lambda_i(0).
\end{equation}
Backward integration from \( \lim_{\tau \to \infty} \Lambda_i(\tau) = 0 \) gives
\begin{equation}
    \nabla_{K_i} J_i
    = \int_0^\infty \bigl( 2 R_{ii} K_i x x^\top - B_i^\top \lambda_i x^\top \bigr)\, d\tau.
\end{equation}
Substituting \(\lambda_i(\tau) = 2 P_i x(\tau)\), where \(P_i\) satisfies~\eqref{eq:Pi_lyap}, and using \(x(\tau) = e^{F \tau} x_0\), the integral becomes
\begin{equation}
    \nabla_{K_i} J_i
    = 2\bigl(R_{ii} K_i - B_i^\top P_i \bigr)
      \int_0^\infty e^{F \tau} x_0 x_0^\top e^{F^\top \tau}\, d\tau.
\end{equation}
Taking the expectation over \(x_0 \sim \mathcal{D}_0\), and, for Hurwitz $F$, identifying the integral as the unique solution of the Lyapunov equation~\eqref{eq:X_lyap}, yields~\eqref{eq:vanilla_gradient}.
\qed
\end{pf}

Within the unified formulation~\eqref{eq:ind_gradient}, the vanilla \gls{pg} is recovered by choosing $C_i^u = I_{m_i}$ and $C_i^x = I_n$.

\subsection{Natural Gradient}
\label{sec:natural}

The vanilla gradient corresponds to the direction of steepest ascent only in Euclidean parameter spaces.
In curved, Riemannian parameter manifolds, this direction is distorted due to local curvature.  
The \emph{natural gradient}, introduced by~\cite{amari1998natural}, corrects for this distortion by weighting the gradient with the inverse of the Riemannian metric tensor $G_i(K)$,
\begin{equation} \label{eq:def_natural}
    \vect\!\left(\nabla_{K_i}^{\mathrm{nat}} J_i(K)\right)
    := G_i^{-1}(K)\, \vect\!\left(\nabla_{K_i} J_i(K)\right),
\end{equation}
thereby recovering the true steepest ascent direction on the manifold, independent of the choice of parameterization.

\vspace{0.3em}
\begin{proposition}
For any $K \in \mathcal{K}$, the natural policy gradient of player $i$ is given by
\begin{equation}
    \nabla_{K_i}^{\mathrm{nat}} J_i(K)
    = 2\bigl(R_{ii} K_i - B_i^\top P_i \bigr).
    \label{eq:natural_gradient}
\end{equation}
\end{proposition}

\begin{pf}
The space of linear policies $\pi_i \colon x \mapsto -K_i x$ is a manifold of linear functions $\mathbb{R}^n \to \mathbb{R}^{m_i}$, naturally equipped with the $L^2$ inner product induced by the closed-loop state-occupation measure
\begin{equation} \label{eq:policy_inner_product}
    \langle \delta\pi_i,\, \delta\pi_i \rangle
    :=
    \mathbb{E}_{x_0 \sim \mathcal{D}_0}\!\left[
        \int_{0}^{\infty}
        \bigl\|\delta\pi_i\bigl(x(\tau)\bigr)\bigr\|^2 d\tau
    \right],
\end{equation}
which is defined independently of any parameterization.
The Riemannian metric tensor $G_i$ in coordinates $\vect(K_i)$ is the unique positive-definite matrix satisfying
\begin{equation} \label{eq:metric_consistency}
    \vect(\delta K_i)^{\!\top} G_i\, \vect(\delta K_i)
    \;=\;
    \langle \delta\pi_i,\, \delta\pi_i \rangle,
\end{equation}
that is, the matrix representation of the parameterization-invariant metric of the manifold in coordinates $\vect(K_i)$.
Substituting $\delta\pi_i(x) = -\delta K_i x$ into~\eqref{eq:metric_consistency} and applying $\|Mx\|^2 = \vect(M)^\top (xx^\top \otimes I)\vect(M)$ gives
\begin{equation}
    G_i
    = \left(
        \mathbb{E}_{x_0 \sim \mathcal{D}_0}\!\left[
            \int_{0}^{\infty} x(\tau)\,x(\tau)^{\!\top} d\tau
        \right]
      \right) \otimes I_{m_i}.
\end{equation}
Inserting the trajectory $x(\tau) = e^{F\tau}x_0$, and, for Hurwitz $F$, identifying the integral as the unique solution of the Lyapunov equation~\eqref{eq:X_lyap}, yields
\begin{equation}
    G_i = X \otimes I_{m_i} \succ 0.
\end{equation}
Substitution into~\eqref{eq:def_natural} and devectorization yield~\eqref{eq:natural_gradient}. \qed
\end{pf}

Within the unified formulation~\eqref{eq:ind_gradient}, the natural \gls{pg} is recovered by choosing $C_i^u = I_{m_i}$ and $C_i^x = X^{-1}$.

\subsection{Quasi-Newton Gradient}
The Newton method optimizes a second-order approximation of the cost function by weighting the gradient with the inverse Hessian
\begin{equation}
    H_i(K):=\frac{\partial^2 J_i(K)}{\partial\, \vect(K_i)^2},
\end{equation}
thereby exploiting local curvature of the cost landscape.
However, numerical evaluation reveals that $H_i(K)$ fails to be positive definite for all $K\in\mathcal{K}$, so exact Newton steps are not globally well defined.

We therefore introduce a Hessian approximation $\tilde{H}_i(K)$ that 
(i) is positive definite for all $K\in\mathcal{K}$ and 
(ii) matches the true Hessian at every feedback Nash equilibrium $K^\star \! \in \mathcal{K}^\mathrm{Nash}$, i.e., $\tilde{H}_i(K^\star)=H_i(K^\star)$. 
The second property ensures that $\tilde{H}_i(K)$ preserves the dominant curvature near equilibria.
Thus, the quasi-Newton \gls{pg} is defined as
\begin{equation} \label{eq:def_newton}
    \vect\big(\nabla_{K_i}^{\mathrm{QN}} J_i(K)\big)
    := \tilde{H}_i(K)^{-1} \,
    \vect\big(\nabla_{K_i} J_i(K)\big).
\end{equation}

\vspace{0.3em}
\begin{proposition}
For any $K \in \mathcal{K}$, the quasi-Newton policy gradient of player $i$ is given by
\begin{equation} \label{eq:quasi_newton_gradient}
    \nabla_{K_i}^{\mathrm{QN}} J_i(K)
    = K_i - R_{ii}^{-1} B_i^\top P_i.
\end{equation}
\end{proposition}

\begin{pf}
    The proposed quasi-Newton gradient~\eqref{eq:quasi_newton_gradient} corresponds to the Hessian approximation $\tilde{H}_i(K) = 2 \, (X\otimes R_{ii})$, which is positive definite for all $K\in\mathcal{K}$ since $X\succ 0$ and $R_{ii}\succ 0$.
    Direct differentiation of~\eqref{eq:cost} yields
    \begin{align}
    \begin{split}
        H_i(K) =
        &2 \bigg[ (X \otimes R_{ii})
        + \left( I_n \otimes \left( R_{ii} K_i - B_i^\top P_i \right) \right) \frac{\partial\, \vect(X)}{\partial\, \vect(K_i)} \\[-0.2em]
        &- (X \otimes B_i^\top) \frac{\partial\, \vect(P_i)}{\partial\, \vect(K_i)} \bigg].
    \end{split}
    \end{align}
    The first term equals $\tilde{H}_i(K)$.
    At any $K^\star \! \in \mathcal{K}^\mathrm{Nash}$, as will be shown in Theorem~\ref{thm:nash_property}, one has $\nabla_{K_i}J_i(K^\star)=0$. From~\eqref{eq:vanilla_gradient}, where $X\succ 0$, it follows that
    \begin{equation}
        R_{ii} K_i^\star = B_i^\top P_i^\star,
    \end{equation}
    which makes the second term zero.  
    For the third term, note that $J_i(K)=\tr(P_i \Sigma_0)$ implies
    \begin{equation}    
        \vect(\nabla_{K_i}J_i(K))
        =
        \left(\frac{\partial\, \vect(P_i)}{\partial\, \vect(K_i)}(K)\right)^{\!\top}
        \vect(\Sigma_0).
    \end{equation}
    Since $\nabla_{K_i}J_i(K^\star)=0$ for arbitrary full-rank $\Sigma_0$, we have
    \begin{equation}
        \frac{\partial\, \vect(P_i)}{\partial\, \vect(K_i)}(K^\star)=0,
    \end{equation}
    which eliminates the third term.  
    Thus, $H_i(K^\star)=\tilde{H}_i(K^\star)$, completing the proof. 
    \qed 
\end{pf}

Within the unified formulation~\eqref{eq:ind_gradient}, the quasi-Newton \gls{pg} is recovered by choosing $C_i^u = \frac{1}{2}R_{ii}^{-1}$ and $C_i^x = X^{-1}$.

\subsection{Stationary Points and Nash Equilibria}

We now analyze the stationary points of the adaptation dynamics~\eqref{eq:gradient_dynamics}.  
Since $\Gamma \succ0$ and the different gradient variants only modify the vector field through the positive definite preconditioner $C(K)\succ0$, all variants induce identical stationary points. Accordingly, we define
\begin{equation}  
    \mathcal{K}^\mathrm{stat} := \bigl\{ K \in \mathcal{K} \mid \nabla_{K_i} J_i(K) = 0, \ \forall \, i \in \mathcal{N} \bigr\}.   
\end{equation}

\vspace{0.3em}
\begin{theorem}
\label{thm:nash_property}
The stationary points of the adaptation dynamics~\eqref{eq:gradient_dynamics} coincide exactly with the feedback Nash equilibria, i.e.,
\begin{equation}
    \mathcal{K}^{\mathrm{stat}}
    =
    \mathcal{K}^{\mathrm{Nash}}.
\end{equation}
\end{theorem}
\begin{pf}
By Definition~\ref{def:FNE}, a point $K^\star \in \mathcal{K}$ is a feedback Nash equilibrium if and only if, for every player $i \in \mathcal{N}$, the gain $K_i^\star$ solves the parameterized single-player problem
\begin{equation}
    \label{eq:ind_LQR}
    \min_{K_i \in \mathcal{K}_i^\star}
    J_i(K_i; K_{\neg i}^\star).
\end{equation}
Since $\mathcal{K}_i^\star$ is open (\cite{bu2019topological}), any minimizer must satisfy the first-order condition
\begin{equation}
    \label{eq:ind_nec}
    \nabla_{K_i} J_i(K_i^\star; K_{\neg i}^\star)=0.
\end{equation}
Moreover, since Assumption~\ref{ass:cost_def} ensures detectability of the parameterized problem, the function $J_i(\cdot;K_{\neg i}^\star)$ satisfies a gradient-dominance inequality~(\cite{bu2020policy}),
\begin{equation}
    J_i(K_i;K_{\neg i}^\star)
    -
    J_i(K_i^{\mathrm{opt}};K_{\neg i}^\star)
    \le
    \lambda_i
    \bigl\|
        \nabla_{K_i}J_i(K_i;K_{\neg i}^\star)
    \bigr\|^2,
\end{equation}
for some $\lambda_i>0$, where $K_i^{\mathrm{opt}}$ denotes the unique global minimizer. Hence, every point satisfying~\eqref{eq:ind_nec} is globally optimal, so the first-order condition is also sufficient.

Therefore, $K^\star$ is a feedback Nash equilibrium if and only if $\nabla_{K_i}J_i(K^\star)=0, \forall i \in\mathcal N$, which is precisely the stationarity condition of~\eqref{eq:gradient_dynamics}. Consequently, $\mathcal K^{\mathrm{stat}} = \mathcal K^{\mathrm{Nash}}$.
\qed
\end{pf}
\section{Numerical Experiments}
\label{sec:numerical_experiments}

We first compare the convergence performance and computation time of the three \gls{pg} methods in a systematic simulation study. We then construct two counterexamples that demonstrate the existence of non-convergent behavior in continuous-time \gls{lq} games.

\subsection{Simulation Study}

\subsubsection{Convergence Speed}

We generate $1000$ random games with $n=4$, $N=3$, and $m_1=m_2=m_3=2$. System, input, and initial gain matrices are repeatedly populated elementwise from $\mathcal{N}(0,1)$ until being closed-loop stable. For each player, $Q_i$ and $R_{ii}$ are diagonal with entries from $U(10^{-3},1)$, while cross penalties $R_{ij}, \ i \neq j,$ are diagonal with entries from $U(0,1)$.
To remove scaling ambiguities while preserving relative player weights, we set $\gamma_i=1$ and apply the normalization
\begin{equation} \label{eq:global_normalization}
    s := \frac{1}{N(N+1)}\sum_{i=1}^N\! \left(\frac{\|Q_i\|_F}{\sqrt n} + \sum_{j=1}^N \frac{\|R_{ij}\|_F}{\sqrt{m_j}}\right)
\end{equation}
uniformly ($\tilde{Q}_i = Q_i / s, \tilde{R}_{ij}=R_{ij}/s, \forall \, i,j\in\mathcal{N}$), yielding a root mean square amplitude of $1$ across all cost matrix entries.
Instances for which the value iteration in~\cite[Algorithm~6]{engwerda2007algorithms} does not converge are resampled.

\begin{figure} [t]
    \centering
    \includegraphics{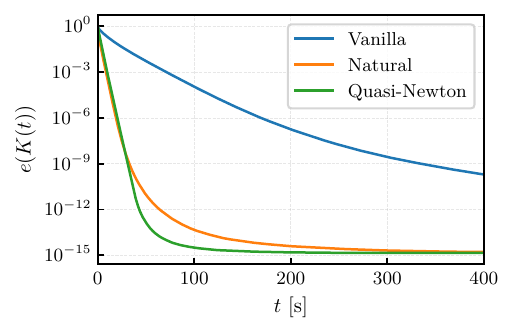}
    \vspace{-1.5em} %
    \caption{Convergence error of proposed policy gradients against simulation time, averaged over $1000$ normalized random games.}
    \label{fig:convergence_speed}
\end{figure}

Each instance is simulated for all three gradients using an adaptive-step solver. Obtaining $K^\star$ from the above value iteration, convergence is quantified by the normalized error
\begin{equation}
    e(K(t)) 
    := \frac{1}{N} \sum_{i=1}^N
    \frac{\| K_i(t)-K_i^\star \|_F}{\| K_i(0)-K_i^\star \|_F},
\end{equation}
whose geometric mean over instances is plotted in Fig.~\ref{fig:convergence_speed}. The vanilla \gls{pg} converges substantially slower than the other two methods. Initially, the natural and quasi-Newton \glspl{pg} proceed at comparable rates, with the natural \gls{pg} marginally ahead; near the equilibrium, the quasi-Newton \gls{pg} takes the lead and reaches numerical precision more rapidly.

A structural difference between the methods is their scaling behavior: 
the quasi-Newton \gls{pg} is invariant under uniform rescaling of the cost parameters due to $R_{ii}^{-1}$ as its preconditioner $C_i^{u}$, effectively yielding a problem-adapted stepsize without manual tuning, whereas the vanilla and natural \glspl{pg} scale proportionally in amplitude and thus, in convergence speed.
The normalization~\eqref{eq:global_normalization} anchors the comparison at a representative cost scale.

As a complementary, scale-independent metric, we measure the geometric path length of each player's trajectory in Euclidean norm. 
Taking the geometric mean over instances, the vanilla and quasi-Newton \glspl{pg} follow paths $7.1\%$ and $2.7\%$ longer than those of the natural \gls{pg} ($22.5\%$ and $1.3\%$ in the policy-space norm induced by~\eqref{eq:policy_inner_product}), with the larger gap for the vanilla \gls{pg} reflecting its misalignment with the policy-space geometry. The natural \gls{pg} traces the most direct route through parameter space, consistent with its construction as the steepest-ascent direction in the policy-space metric, while the quasi-Newton \gls{pg} follows a marginally longer path, its convergence advantage being confined to the final phase near the equilibrium.

\begin{figure}[t]
    \centering
    \includegraphics{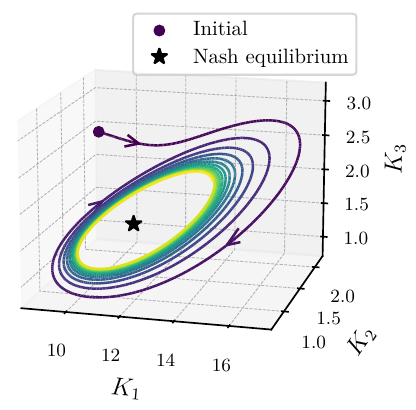}
    \vspace{-1.0em} %
    \caption{Trajectory of the vanilla gradient dynamics in a scalar three-player game converging to an attracting limit cycle. Color indicates temporal evolution.}
    \label{fig:limit_cycle}
\end{figure}

\subsubsection{Computation Time}

To quantify computational demands, we evaluate each gradient formula over a grid of state--input dimensions \(n \times m_i \in \{1,\dots,20\}^2\) with \(1000\) random instances per configuration, where all matrices are dense with entries from \(\mathcal{N}(0,1)\). Table~\ref{tab:computation_times} reports the average computation time per evaluation.

\begin{table}[hb]
    \centering
    \caption{Computation time of proposed gradient methods per gradient evaluation, averaged across all tested state and input dimensions.}
    \begin{tabular}{c c c}
        \hline
        Vanilla & Natural & Quasi-Newton \\
        \hline
        $871\, \mathrm{\mu s}$ & $462\, \mathrm{\mu s}$ & $491\, \mathrm{\mu s}$ \\
        \hline
    \end{tabular}
    \label{tab:computation_times}
\end{table}

The vanilla \gls{pg}, which yields the slowest convergence, also incurs by far the largest computation time. 
The quasi-Newton \gls{pg} adds only a modest overhead of \(6.3\%\) relative to the natural \gls{pg}: although Hessian inversion is often regarded as computationally prohibitive, the Kronecker structure of the Hessian approximation significantly simplifies this operation, which is thus overshadowed by the cost of solving the Lyapunov equations. The natural and quasi-Newton \glspl{pg} are therefore competitive in both convergence and computation time, while both outperform the vanilla \gls{pg} across both criteria.

\subsection{Illustrative Examples of Non-Convergent Behavior}

\subsubsection{Attracting Limit Cycle}
An attracting limit cycle emerges in the scalar three-player game for the parameter set
\[
\begin{array}{@{}rlrlrlrl@{}}
A &= 0, & B_1 &= 1, & B_2 &= 1, & B_3 &= 1,
\\
Q_1 &= 1, & R_{11} &= 0.3, & R_{12} &= 20, & R_{13} &= 10,
\\
Q_2 &= 10, & R_{21} &= 0, & R_{22} &= 1, & R_{23} &= 10,
\\
Q_3 &= 10, & R_{31} &= 0, & R_{32} &= 20, & R_{33} &= 1.
\end{array}
\]
A corresponding trajectory induced by the vanilla \gls{pg} is shown in Fig.~\ref{fig:limit_cycle}. Although such cycles appear to be rare in our experiments, we observed them across various state and input dimensions, player counts, and in all gradient variants, indicating that they are not isolated artifacts of a particular configuration.

\begin{figure} [t]
    \centering
    \includegraphics{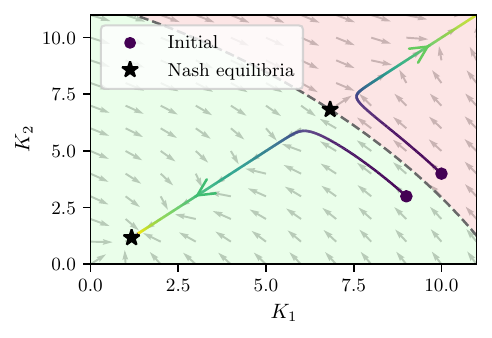}
    \vspace{-1.4em} %
    \caption{Convergent (green) and divergent region (red) of the vanilla gradient dynamics in a scalar two-player game, each with an exemplary trajectory. Color of the trajectories indicate temporal evolution.}
    \label{fig:divergence}
\end{figure}

\subsubsection{Unbounded Divergence}
Saddle-induced unbounded divergence occurs in the scalar two-player game with
\[
\begin{array}{@{}c@{}}
A = -1,\qquad B_1 = B_2 = 0.1,\qquad Q_1 = Q_2 = 2,\\
R_{11} = R_{22} = 0.1, \qquad R_{12} = R_{21} = 0.55.
\end{array}
\]
Two representative trajectories generated by the vanilla \gls{pg} are shown in Fig.~\ref{fig:divergence}. Depending on the initial condition, they illustrate convergence to the attracting equilibrium or divergence to infinity after being repelled by the saddle-type equilibrium. The background color indicates the regions of initial conditions yielding these outcomes, which are separated by the stable manifold of the saddle-type equilibrium.
We verified the absence of additional feedback Nash equilibria with the algebraic geometry method of~\cite{possieri2015algebraic}.
The unbounded divergence scenario is noteworthy: prior discrete-time work has reported only local divergence through saddle points. 
In particular, \cite{salizzoni2025convergence} showed that in scalar two-player systems without cross penalties $R_{ij}$, saddle equilibria lie exclusively on separatrices between attracting feedback Nash equilibria and cannot induce unbounded divergence.
Our construction demonstrates that this phenomenon does not generalize. 
Even in a scalar two-player game with $R_{ij}\succeq0$, saddle-induced unbounded divergence can arise, emphasizing the importance of accounting for such effects in safety-critical applications.
\section{Conclusion}
\label{sec:conclusion}

We introduced the vanilla, natural, and quasi-Newton \glspl{pg} for continuous-time \gls{lq} games, provided a unified representation clarifying their structural relationship, and showed that all three variants admit exactly the feedback Nash equilibria as their common set of stationary points. We further conducted a large-scale numerical comparison on randomly generated games and demonstrated via 
counterexamples that non-convergent phenomena persist in continuous time.
The empirical results confirm that the natural and quasi-Newton \glspl{pg} outperform the vanilla gradient in both convergence and computation, with differences between the two confined to near-equilibrium behavior and modest computational overhead.
Regarding non-convergent behavior, the constructed counterexamples show that learning in continuous-time \gls{lq} games can exhibit attracting limit cycles and saddle-induced divergence, mirroring phenomena observed in discrete-time \gls{lq} games. This demonstrates that such pathologies are not artifacts of temporal discretization but are rather consequences of the complexity of multi-agent learning.
Overall, our findings indicate that gradient-based adaptation can exhibit non-convergent dynamics even in fully model-based and structured settings, underscoring the need for a rigorous analytical understanding of these phenomena.
Future research will focus on characterizing the mechanisms responsible for non-convergent behavior and identifying structural conditions that guarantee convergence.

\section*{DECLARATION OF GENERATIVE AI AND AI-ASSISTED TECHNOLOGIES IN THE WRITING PROCESS}
During the preparation of this work the authors used ChatGPT in order to refine the writing. After using this tool, the authors reviewed and edited the content as needed and take full responsibility for the content of the publication.

\bibliography{./03_bib/bibliography_shared.bib}

\end{document}